\documentclass[11pt,a4paper,oneside]{article}
\usepackage[T1]{fontenc}
\usepackage{lmodern,microtype}
\usepackage[margin=27mm,top=25mm,bottom=26mm,headheight=14pt,headsep=14pt,footskip=28pt]{geometry}
\usepackage{amsmath,amsthm,amssymb,mathtools}
\usepackage{setspace,booktabs,fancyhdr,enumitem,needspace}
\usepackage{tikz}
\usetikzlibrary{arrows.meta}
\newcommand{\colourings}{\operatorname{col}}
\usepackage[authoryear,round]{natbib}
\setcitestyle{aysep={},notesep={, },citesep={;}}
\usepackage[unicode,hidelinks,pdfdisplaydoctitle]{hyperref}
\hypersetup{pdftitle={Detecting K(2,t) minors with two homomorphism counts},pdfauthor={Marek Gałązka and Hanna Wdowicka},
 pdfsubject={Graph minors, oddomorphisms and non-adaptive query algorithms}}
\newtheorem{theorem}{Theorem}
\newtheorem{lemma}[theorem]{Lemma}
\newtheorem{corollary}[theorem]{Corollary}
\newtheorem{proposition}[theorem]{Proposition}
\newcommand{\K}{K_{2,t}}
\newcommand{\F}{\mathcal F_t}
\newcommand{\C}{\mathcal C}
\newcommand{\HH}{\mathcal H}
\newcommand{\FF}{\mathbb F_2}
\newcommand{\mi}{\preccurlyeq}
\newcommand{\hc}{\operatorname{hom}}
\newcommand{\Ex}{\operatorname{Excl}}
\newcommand{\Cl}{\operatorname{Cl}}
\newcommand{\cc}{\operatorname{cc}}
\newcommand{\Aut}{\operatorname{Aut}}
\newcommand{\rk}{\operatorname{rank}}
\newcommand{\im}{\operatorname{im}}
\newcommand{\arx}[1]{\href{https://arxiv.org/abs/#1}{arXiv:#1}}
\newcommand{\doi}[1]{\href{https://doi.org/#1}{doi:#1}}
\newcommand{\mail}[1]{\href{mailto:#1}{\nolinkurl{#1}}}
\newcommand{\orcid}[1]{\href{https://orcid.org/#1}{ORCID #1}}
\newcommand{\para}[1]{\par\smallskip\noindent\textbf{#1}\enspace}
\setlist[enumerate]{label=(\arabic*),leftmargin=2.4em,nosep}
\begin{document}
\thispagestyle{plain}
\begin{center}
{\LARGE\bfseries Detecting \(\boldsymbol{K_{2,t}}\) minors with\\two homomorphism counts\par}
\vspace{12pt}
{\large Marek Gałązka\(^{1}\) \qquad Hanna Wdowicka\(^{2}\)\par}
{\small
\(^{1}\)Faculty of Mathematics and Computer Science, Adam Mickiewicz University, Poznań, Poland\\
\mail{galazka@amu.edu.pl}\quad \orcid{0000-0003-0723-6617}\\
\(^{2}\)Department of Statistics, Poznań University of Economics and Business, Poznań, Poland\\
\mail{hanna.wdowicka@ue.poznan.pl}\quad \orcid{0000-0003-2045-9831}\\
Corresponding author: Marek Gałązka
}
\end{center}

\begin{abstract}
\noindent
For every integer \(t\ge3\) we construct two fixed simple graphs \(A_t,B_t\),
each on \((t+1)(2^t+2t)\) vertices. An input graph \(X\) excludes the
complete bipartite graph \(\K\) as a minor exactly when the numbers of
homomorphisms from \(X\) to \(A_t\) and \(B_t\) are equal and positive.
For any pair of simple graphs implementing this rule we prove a lower bound of
order \(t^2/\log t\) on the number of vertices in each graph. In the reverse direction,
no finite list of fixed counts into \(X\) decides the same property,
even on connected bipartite inputs of known order.

An oddomorphism is a homomorphism satisfying parity conditions on
neighbourhoods and vertex preimages. A weak oddomorphism satisfies
these conditions on some subgraph of its domain. We find a rooted
\(\K\)-minor in every graph admitting an oddomorphism to \(\K\).
Neuen and Seppelt established the minor implication for sources of
treewidth at most two. Our proof works for arbitrary sources.

We modify Roberson's looped targets so that a strict inequality between
the counts detects an oddomorphism from a minor of the input. On \(t\)
internally disjoint paths of length three with common endpoints, the
original targets for \(\K\) give equal counts and the modified counts
differ by \(6^t t!\). For a proper minor-closed class containing \(K_1\)
and closed under disjoint unions, the pair built from its minimal
obstructions recognises the class exactly when it is closed under weak
oddomorphisms. A counterexample of Kristjánsson supplies a class for
which every pair fails under the same rule.
\end{abstract}
\noindent\textbf{Keywords}\quad graph minors, homomorphism counts, oddomorphisms, query algorithms

\Needspace{5\baselineskip}
\section{Introduction}\label{sec:intro}

Can two homomorphism counts detect a prescribed minor? Even on connected
bipartite inputs the direction of the maps matters.

\para{Graphs and queries.}
Graphs are finite, undirected and simple unless explicitly stated otherwise.
The order of \(G\) is \(|V(G)|\). Write \(K_q\) for the clique of order \(q\),
\(K_{s,t}\) for the complete bipartite graph with parts of sizes \(s,t\),
and \(C_\ell\) for the cycle of length \(\ell\).
A \emph{homomorphism} from \(F\) to \(G\) is a map \(V(F)\to V(G)\)
that preserves adjacency. We write \(F\to G\) for existence and
\(\hc(F,G)\) for the number of such maps.

A \emph{right query} with target \(G\) returns \(\hc(X,G)\) and a \emph{left query}
returns \(\hc(G,X)\). We use exact integer answers. Queries are
\emph{non-adaptive} when their choice is independent of earlier answers.
Here the query graphs are fixed before seeing \(X\), independently
even of its order. For example, \(\hc(X,K_q)\) counts the proper
\(q\)-colourings of \(X\), since adjacent vertices must receive different colours.
Write \(\chi(X)\) for the minimum number of colours needed, with
\(\chi(X)=0\) for the empty graph.

\para{Minors.}
We write \(H\mi X\) if \(H\) is obtainable from \(X\) by vertex
deletions, edge deletions and edge contractions, discarding loops and
merging parallel edges. Equivalently, a \emph{model} of \(H\) in \(X\)
consists of pairwise disjoint, nonempty, connected \emph{branch sets},
one per vertex of \(H\), with an edge between the corresponding sets
for every edge of \(H\). Extra edges are allowed. A class is
\emph{minor-closed} if it contains all minors of its members.
A \emph{minimal obstruction} for a class is a graph outside it
all of whose proper minors belong to it. Write
\(\Ex(H)=\{X:H\not\mi X\}\) and \(\F=\Ex(\K)\).

For every \(t\ge3\), Corollary~\ref{cor:test} gives explicit simple targets \(A_t,B_t\) of order
\((t+1)(2^t+2t)\) for which
\begin{equation}\label{eq:recognition}
 X\in\F\quad\Longleftrightarrow\quad
 \hc(X,A_t)=\hc(X,B_t)>0 .
\end{equation}
For example, two targets on 56 vertices suffice for \(t=3\).
Positivity matters because both counts into any fixed simple targets
vanish on sufficiently large cliques. We measure the information
provided by the queries. Evaluating an exact count is a separate
computational problem. In Section~\ref{sec:limits} we also prove
that every pair implementing~\eqref{eq:recognition} has at least
\(2t+2\) vertices in each target and that the order grows at least
as fast as \(t^2/\log t\).

\para{Two quantifier orders.}
For a graph class \(\C\), write \(G_0\equiv_{\C} G_1\) if
\(\hc(F,G_0)=\hc(F,G_1)\) for all \(F\in\C\). Its
\emph{homomorphism distinguishing closure} is
\[
 \Cl(\C)=\{X: G_0\equiv_{\C}G_1\ \Longrightarrow\
 \hc(X,G_0)=\hc(X,G_1)\ \text{for all simple }G_0,G_1\}.
\]
The class is \emph{homomorphism distinguishing closed} (h.d.-closed)
if \(\Cl(\C)=\C\). In that case, for each \(X\notin\C\) there is a pair
agreeing on \(\C\) and disagreeing on \(X\). The pair may depend on \(X\).
In~\eqref{eq:recognition} the pair depends only on \(t\), and the decision
rule also rejects two zero answers. We prove both statements for \(\F\).

\para{Parity conditions.}
Write \(N_G(v)\) for the set of neighbours of \(v\) in \(G\) and
\(N_G[v]=N_G(v)\cup\{v\}\). For \(S\subseteq V(G)\), write \(G[S]\)
for the subgraph induced by \(S\) and \(G-S\) for the subgraph induced
by its complement. In set operations we identify a component with its
vertex set. For a homomorphism \(\phi:W\to H\), the
\emph{fibre} over \(h\) is the set \(\phi^{-1}(h)\) of vertices mapped
to \(h\). Following \citet[Definition 3.9]{R}, a vertex \(v\) of \(W\)
is \emph{odd} if all the numbers
\[
  |N_W(v)\cap\phi^{-1}(j)|,\qquad j\in N_H(\phi(v)),
\]
are odd. It is \emph{even} if all are even. If \(\phi(v)\) is isolated in \(H\), both conditions hold vacuously. The targets in our parity arguments have
no isolated vertices.

The map \(\phi\) is an \emph{oddomorphism} if every vertex is odd or even
and each fibre contains an odd number of odd vertices. Thus \(\phi\)
is surjective. It is a \emph{weak oddomorphism} if its restriction
to some subgraph of \(W\), possibly non-induced, is an oddomorphism
to the same \(H\), with degrees counted in that subgraph. A class
\(\C\) is \emph{closed under weak oddomorphisms} if \(W\in\C\) and
a weak oddomorphism \(W\to H\) imply \(H\in\C\).

\para{Earlier results.}
The classical theorem of \citet{Lov} says that homomorphism counts
from all graphs determine a finite graph up to isomorphism.
Restricting the source graphs yields coarser equivalences, many of
which also have logical or algorithmic descriptions
\citep{Dvo,DGR,Sep23}. This raises a converse question. Given such
an equivalence, which additional source graphs can one allow without
refining it? The answer is encoded by \(\Cl(\C)\).

\citet[Conjecture 4 and Question 5]{R} proposed h.d.-closedness for all
classes closed under minors and disjoint unions, and asked whether a weak
oddomorphism from \(F\) to \(H\) always forces \(H\mi F\). The second
question arises from parity constructions related to the graphs of
\citet{CFI}. A positive answer would imply the conjecture.
\citet{K1} disproved the general minor implication and proved a
sufficient condition for h.d.-closedness involving an operation on pairs
of edges (Section~\ref{sec:root}). In a subsequent preprint,
\citet{K2} disproved the general closure conjecture. We prove the minor
implication for every target \(\K\) and show how to prescribe one
singleton branch set.

Recall that a \emph{tree decomposition} assigns a set of vertices, called
a bag, to each node of a tree. For each vertex the nodes whose bags
contain it must induce a nonempty subtree. For each edge there must
be a bag containing both ends.
The \emph{treewidth} is the minimum, over all such decompositions, of the
largest bag size minus one.

The closest positive result is that of \citet[Lemma 5.23 and
Theorem 5.24]{NS}. All references to their results use the numbering of the full version.
They prove the minor implication for sources of treewidth at most two
and obtain h.d.-closedness for \(\Ex(K_4)\cap\F\). See also
\citet[Theorem 6.3.15]{S}. Section~\ref{sec:root} removes the restriction
on the source and explains how earlier results already give the
closure statement for \(t=3\).

For the query problem we use the distinction between left and right
counts studied by \citet{Q}, \citet{C} and \citet{Q2}. Both the choice
of allowed targets and adaptivity affect the model. In particular, the
adaptive right-query result for relational structures in
\citet[Section 4.3]{Q2} permits loops and an input-dependent second query.
Our final targets are simple and both queries are fixed.

\para{Approach.}
In Roberson's looped auxiliary graphs, a vertex consists of a label from the
base graph \(H\) and a local choice of bits. The comparison of counts
detects an oddomorphism from a subgraph to \(H\). In Section~\ref{sec:pair}
we force adjacent vertices with the same label to agree on all bits.
This makes the comparison detect an oddomorphism from a minor.
Section~\ref{sec:classes} combines the targets for all minimal obstructions
of a class and proves a converse for this construction. Section~\ref{sec:theta}
computes exactly how contractions change the counts on equal-length paths.
Section~\ref{sec:left} determines the smallest left test for a particular
pair of inputs and gives lower bounds for right queries. We collect the
main notation in Table~\ref{tab:notation}.

\begin{table}[htbp]
\centering
\caption{Notation for queries, classes and targets.}\label{tab:notation}
\small
\begin{tabular}{@{}p{.26\linewidth}p{.69\linewidth}@{}}
\toprule
Symbol & Meaning\\
\midrule
\(\hc(X,G),\ \hc(G,X)\) & Right and left counts, respectively, on input \(X\)\\
\(H\mi X,\ \F\) & Minor containment and the class excluding \(\K\)\\
\(\Cl(\C)\) & Sources whose counts are determined by those from \(\C\)\\
\(R_\varepsilon(H),\ U_\varepsilon(H)\) & Looped targets for subgraphs and minors, respectively\\
\(D_f,\ M_f\) & Contracted graph and parity matrix for a labelling \(f\)\\
\(T_\varepsilon(H,q)\) & Simple target obtained using \(q\) colours\\
\(A_t,B_t\) & The two simple targets for \(\K\)\\
\(Z_0,Z_1\) & The two simple targets for an obstruction set\\
\bottomrule
\end{tabular}
\end{table}

\section{A rooted minor from a parity cut}\label{sec:root}
In \(\K\) distinguish a part of size two and call its two vertices the
\emph{poles}. The rooted model and the closure theorem below include
the three-vertex path \(K_{2,1}\) and the four-cycle \(K_{2,2}\).
The assumption \(t\ge3\) in the later automorphism count distinguishes
the two parts by degree.

\Needspace{5\baselineskip}
\begin{theorem}[Rooted model]\label{thm:root}
Let \(t\ge1\) and let \(\phi:W\to\K\) be an oddomorphism. Write \(a,b\)
for the two poles and \(x_1,\ldots,x_t\) for their common neighbours.
For every odd vertex \(y\) above either pole, \(W\) has a \(\K\)-model
whose poles are \(\{y\}\) and a component of \(W-N_W[y]\), with singleton
branch sets \(\{u_i\}\) satisfying \(\phi(u_i)=x_i\) for \(1\le i\le t\).
\end{theorem}

\begin{proof}
Put \(\mathcal P=\phi^{-1}(\{a,b\})\), \(W_i=\phi^{-1}(x_i)\), and let \(\mathcal O\) be
the odd vertices in \(\mathcal P\). The two pole fibres each contribute an odd number to \(|\mathcal O|\), so \(|\mathcal O|\) is even. Since \(\mathcal P\) is independent, its
only vertex in the closed neighbourhood \(N_W[y]\) is \(y\). Thus some
component \(C\) of \(W-N_W[y]\) contains an odd number of elements of \(\mathcal O\).
Fix this one component for all \(i\).

Let \(e_W(S,T)\) count edges between disjoint sets \(S,T\). For each \(i\),
\begin{align}
 e_W(C\cap \mathcal P,W_i)&\equiv |C\cap\mathcal O|\equiv1\pmod2,\label{eq:row}\\
 e_W(C\cap \mathcal P,C\cap W_i)&=\sum_{u\in C\cap W_i}\deg_W(u)\equiv0\pmod2.
 \label{eq:col}
\end{align}
The first line uses the parity at each vertex above a pole. For the second,
each \(u\in C\cap W_i\) has all its neighbours in \(\mathcal P\), and none is
\(y\). They all survive the deletion and therefore lie in \(C\). The two
pole-fibre degrees of \(u\) have the same parity, so their sum is even.

Every neighbour of \(C\cap \mathcal P\) outside \(C\) lies in \(N_W(y)\).
Subtracting~\eqref{eq:col} from~\eqref{eq:row} gives
\[
 \sum_{u\in N_W(y)\cap W_i}|N_W(u)\cap C|\equiv1\pmod2.
\]
Choose \(u_i\) with an odd number of neighbours in \(C\). These vertices
are distinct because their fibres are disjoint. Each touches both \(y\)
and \(C\), giving the required model.
\end{proof}

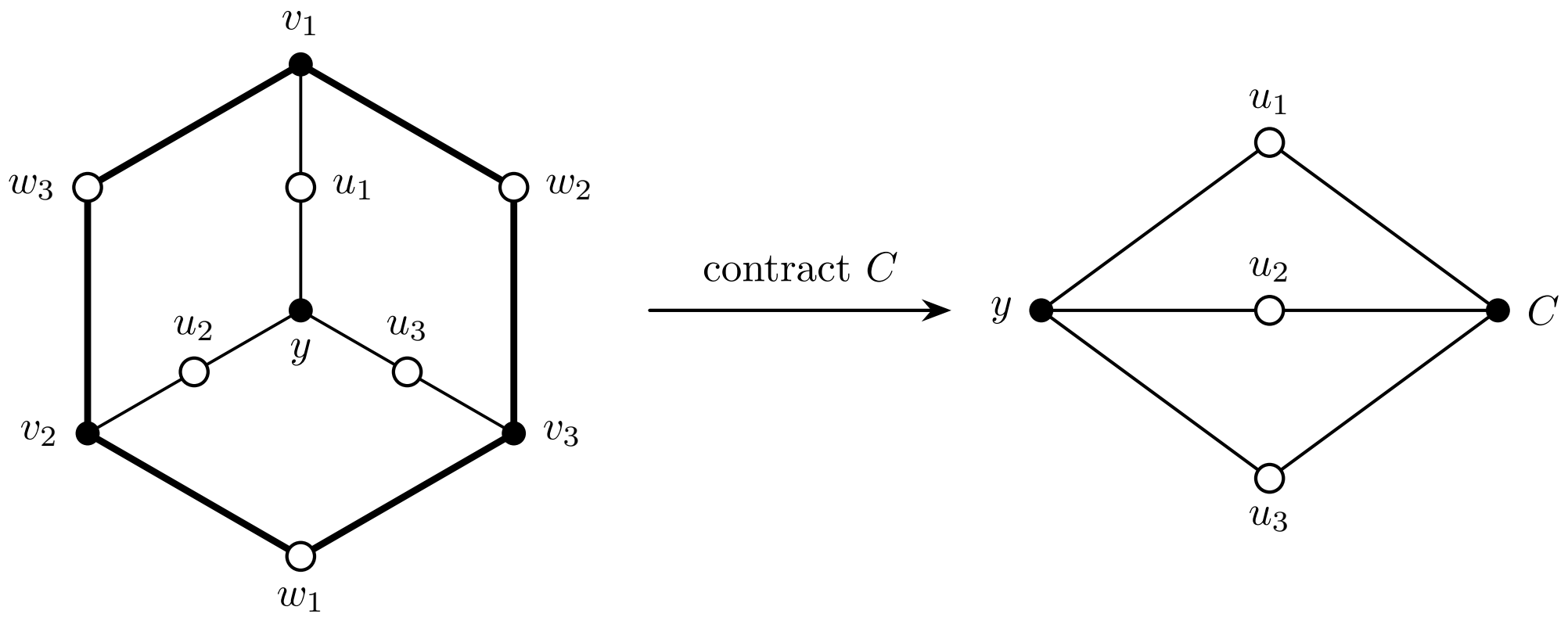
\begin{figure}[htbp]
\centering
\begin{tikzpicture}[x=1cm,y=1cm,font=\small,line join=round,line cap=round,
 dot/.style={circle,fill=black,inner sep=2.05pt},
 mid/.style={circle,draw,fill=white,line width=.8pt,inner sep=2.35pt}]
 \coordinate (y) at (0,0);
 \foreach \idx/\ang in {1/90,2/210,3/330}{
   \coordinate (v\idx) at (\ang:2.08);
   \coordinate (u\idx) at (\ang:1.04);
   \draw[line width=.72pt] (y)--(v\idx);
 }
 \foreach \idx/\ang in {1/270,2/30,3/150}{
   \coordinate (w\idx) at (\ang:2.08);
 }
 \draw[line width=1.65pt] (v1)--(w2)--(v3)--(w1)--(v2)--(w3)--cycle;
 \node[dot,label=below:$y$] at (y) {};
 \foreach \idx/\place in {1/above,2/left,3/right}
   \node[dot,label=\place:$v_{\idx}$] at (v\idx) {};
 \foreach \idx/\place in {1/below,2/right,3/left}
   \node[mid,label=\place:$w_{\idx}$] at (w\idx) {};
 \foreach \idx/\place in {1/right,2/above,3/above}
   \node[mid,label=\place:$u_{\idx}$] at (u\idx) {};
 \draw[-{Stealth[length=2.5mm]},line width=.8pt] (2.95,0)--(5.50,0)
   node[midway,above=3pt]{contract \(C\)};
 \coordinate (r) at (6.26,0);
 \coordinate (c) at (10.12,0);
 \foreach \idx/\yy in {1/1.42,2/0,3/-1.42}{
    \draw[line width=.78pt] (r)--(8.19,\yy) node[mid] {}--(c);
 }
 \node[above=3pt] at (8.19,1.42) {\(u_1\)};
 \node[above=3pt] at (8.19,0) {\(u_2\)};
 \node[below=3pt] at (8.19,-1.42) {\(u_3\)};
 \node[dot,label=left:$y$] at (r) {};
 \node[dot,label=right:$C$] at (c) {};
\end{tikzpicture}
\begingroup\doublespacing
\caption{The rooted model in Theorem~\ref{thm:root}. Contracting the bold
cycle leaves \(y\) and the three representatives \(u_i\) as singletons.}\label{fig:cut}
\endgroup
\end{figure}

\para{A six-cycle as a branch set.}
The graph in Figure~\ref{fig:cut} has ten vertices. Its edge set is
\[
 \{yu_i,u_iv_i:1\le i\le3\}\ \cup\
 \{w_iv_j:1\le i,j\le3,\ i\ne j\}.
\]
Map \(y\) to \(a\),
each \(v_i\) to \(b\), and both \(u_i,w_i\) to \(x_i\). Each \(u_i\)
has one neighbour over each pole. Each \(w_i\) has two over \(b\)
and none over \(a\). Thus the \(w_i\) are even and all other vertices
are odd. Deleting \(N_W[y]\) leaves the six-cycle \(C\) with three odd
vertices above \(b\). All three \(u_i\) touch this same component.

\para{Extracting the model.}
Given \(\phi,y\) and adjacency lists for \(W\), mark the odd pole
vertices using the parity of their numbers of neighbours in \(W_1\). Mark \(N_W[y]\), traverse
the remaining components and count marked poles in each. Scan the boundary
of the chosen component once to retain one neighbour of \(y\) per label \(x_i\).
This takes \(O(|V(W)|+|E(W)|)\) time, since \(t\le |V(W)|\). For a weak
oddomorphism we require its witnessing subgraph \(W\) as part of the input.
The neighbourhoods and components in the theorem are those of \(W\).

\para{Why two poles matter.}
With three poles, deleting the closed neighbourhood of one odd pole
leaves an even total of odd vertices over the poles. In fact there
may be just one remaining component. Start with the identity on
\(K_{3,t}\) with poles \(a,b,c\). Add vertices \(b',c'\) over
\(b,c\) and two vertices over \(x_1\), each adjacent precisely to
\(b,b',c,c'\). All four new vertices are even and all original
parities are unchanged. Deleting \(N[a]\) leaves a connected graph
with exactly two odd vertices above poles.

There is a second obstruction. At a vertex over \(x_i\) the sum of three odd
degrees is odd, so the cancellation in~\eqref{eq:col} fails.
Having the same neighbourhood at all vertices on one side of a
complete bipartite graph therefore does not suffice for this proof.
Even with four poles the cut would supply only two pole branch sets.

\para{Transferring an oddomorphism through a minor.}
\citet[Lemma 5.6]{R} proves that if \(F\) admits a weak oddomorphism
to \(G\), then for \emph{every} minor \(H\) of \(G\) there is a minor
of \(F\) admitting an oddomorphism to \(H\). We record the special
case we need. Our proof describes the contractions simultaneously
for a given model and gives the same conclusion as Roberson's lemma.

\Needspace{5\baselineskip}
\begin{lemma}[Minor transfer, Roberson]\label{lem:transfer}
Suppose \(F\) has a weak oddomorphism to \(G\) and \(H\mi G\) is connected
with at least one edge. Some minor of \(F\) admits an oddomorphism to \(H\).
\end{lemma}

\begin{proof}
Take a witness \(W\subseteq F\) with oddomorphism \(\phi:W\to G\).
Choose disjoint trees \(T_h\) spanning the branch sets of an \(H\)-model
in \(G\), together with one joining edge for each edge of \(H\). Keep
the vertices over these trees and all preimages of the tree edges and
the chosen joining edges. Consider a vertex \(v\) above \(z\in V(T_h)\).
For each neighbour \(z'\) retained at \(z\), we have kept every edge
from \(v\) to the fibre over \(z'\). Its count into that fibre is
unchanged. Neighbours omitted at \(z\) no longer enter the parity
condition, and at least one incident edge at \(z\) survives in the
model since \(H\) is connected and nontrivial. Thus the original
odd and even marks remain valid.

For a fixed \(h\), consider the graph over \(T_h\) using only preimages of
its tree edges, including isolated vertices. In each component \(D\) the
parity of the number of marked odd vertices above \(z\in V(T_h)\) is
independent of \(z\). Indeed, for a tree edge \(zz'\), count the preimage
edges in \(D\) from either end. Call this common bit \(p_D\). For a
one-vertex tree use the mark of the singleton component. Summing \(p_D\)
over the components above \(T_h\) gives one modulo two, by counting above
any fixed \(z\).

Between any two such components retain one joining edge if their number
of joining edges is odd, and none otherwise. Contract each component
to a vertex labelled \(h\). Each joining edge links components
over different trees. Keeping at most one edge per component pair
before contraction prevents parallel edges. Discarding internal
edges now gives a simple minor of \(F\).
For each neighbour \(h'\) of \(h\), the number of neighbours of the new
vertex in the fibre over \(h'\) has parity \(p_D\), by counting at the endpoint
in \(T_h\) of the chosen joining edge. Deleting pairs preserved this
parity. Thus the labels define an oddomorphism.
\end{proof}

\Needspace{5\baselineskip}
\begin{theorem}\label{thm:closed}
For every \(t\ge1\), \(\F\) is closed under weak oddomorphisms and is
homomorphism distinguishing closed.
\end{theorem}
\begin{proof}
If \(F\) has a weak oddomorphism to \(G\) and \(\K\mi G\), then
Lemma~\ref{lem:transfer} gives \(W'\mi F\) with an oddomorphism to \(\K\).
By Theorem~\ref{thm:root}, \(\K\mi W'\mi F\). This proves weak
oddomorphism closure by contraposition. For h.d.-closedness, fix
\(X\notin\F\) and put \(q=\chi(X)\). Use the simple targets of
Corollary~\ref{cor:test}. The first count is always at least the second
by Theorem~\ref{thm:pair} and~\eqref{eq:product}. The first assertion
of the corollary gives strict inequality on \(X\) and equality on every
member of \(\F\). Thus \(X\notin\Cl(\F)\). That assertion follows
from Theorems~\ref{thm:root} and~\ref{thm:pair} for every \(t\ge1\).
\end{proof}

This also follows from the general criterion of
\citet[Theorem 6.2]{R}. The direct argument makes explicit why the
palette may depend on the graph being separated.

\para{Strict hierarchy.}
The relation \(\equiv_{\mathcal F_{t+1}}\) strictly refines
\(\equiv_{\F}\). Indeed, \(\F\subseteq\mathcal F_{t+1}\) and
\(\K\in\mathcal F_{t+1}\setminus\F\). A separating pair follows from
Theorem~\ref{thm:closed}. Explicitly, the two simple graphs of
\citet[Definition 3.1 and Theorem 3.13]{R} for base \(\K\) have
\(2^t+2t\) vertices each. They agree on \(\F\) by Theorem~\ref{thm:root}
and differ on \(\K\) by the identity map.

\para{The case \(t=3\).}
A graph is \emph{outerplanar} if it has a plane drawing with all vertices
on the boundary of the unbounded face. A \emph{one-vertex sum} identifies
one vertex of each of two disjoint graphs. A connected graph on at least
three vertices is \emph{2-connected} if deleting any one vertex leaves it
connected.

Every 2-connected \(K_{2,3}\)-minor-free graph is outerplanar or \(K_4\).
Indeed, by \citet[Theorem 1]{CH}, a non-outerplanar graph contains a
subdivision of \(K_4\) or \(K_{2,3}\), obtained by replacing edges with
internally disjoint paths. A proper subdivision of \(K_4\) already has
a \(K_{2,3}\)-minor. Between the ends of a subdivided edge there are
three internally disjoint paths of length at least two. The same holds
if an unsubdivided \(K_4\) has an additional path between two of its
vertices with nonempty interior outside the clique. If there is a
component outside the clique, 2-connectivity supplies two distinct
attachment vertices and hence such a path.

To check the converse under gluing, consider a 2-connected minor of
a one-vertex sum with common vertex \(v\). If no branch set contains
\(v\), connectedness places the model on one side. Otherwise all the
other branch sets lie on one side, since deleting the corresponding
vertex of the minor leaves it connected. Intersect the branch set
containing \(v\) with that side, retaining \(v\). Any excursion into
the other side must leave and return through \(v\), so this intersection
is connected and preserves all the required adjacencies. Thus the
minor occurs in a summand.

It follows by decomposing at cut vertices that \(\mathcal F_3\) is
generated from outerplanar graphs and graphs on at most four vertices
by disjoint unions and one-vertex sums. The starting families are
subgraph-closed and closed under weak oddomorphisms, by
\citet[Theorem 5.24]{NS} and by surjectivity, respectively.
Their union has both properties. By \citet[Lemma 5.14]{NS}, closing
any such family under disjoint unions and one-vertex sums preserves
closure under weak oddomorphisms. This recovers the \(t=3\) closure
statement, while Theorem~\ref{thm:root} also specifies the branch sets.

\para{Why split-off closure does not apply.}
\emph{Splitting off} a path \(u,v,w\) deletes \(uv,vw\) and adds \(uw\).
A \emph{split-off minor} allows this operation alongside subgraph
selection and contraction, with parallel edges allowed at intermediate
steps \citep{K1}. The criterion of \citet[Corollary 27]{K1} requires
closure under these operations. For \(t\ge3\), identify one vertex
\(v\) of two copies of \(K_{t+1}\) and denote
their remaining vertices by \(a_1,\ldots,a_t\) and \(b_1,\ldots,b_t\).
The sum belongs to \(\F\) by the preceding gluing argument, since
\(\K\) is 2-connected for \(t\ge3\) and neither summand has enough
vertices to contain it as a minor. Splitting off the pairs
\(a_iv,vb_i\) deletes these edges and adds the matching \(a_ib_i\).
Between \(a_1\) and \(b_2\) there are now paths through \(b_1\), through
\(a_2\), and through \(a_i,b_i\) for \(3\le i\le t\). Shortening these
\(t\) internally disjoint paths to length two gives a \(\K\)-minor.

\section{Encoding contractions by equality of states}\label{sec:pair}

Fix a connected simple graph \(H\) with at least one edge, a root
\(r\in V(H)\), and a bit \(\varepsilon\in\FF\), where \(\FF\) is the field of two
elements. Write \(E_H(h)\) for the set of edges incident with \(h\).
The indicator \(\mathbf 1_{\mathcal A}\) equals one when \(\mathcal A\)
holds and zero otherwise.
The auxiliary graph \(U_{\varepsilon}(H)\) allows loops. Its vertices,
called \emph{states}, consist of a label \(h\) and one bit per incident edge,
\[
 (h,s),\qquad h\in V(H),\quad s\in\FF^{E_H(h)},\qquad
 \sum_{e\in E_H(h)}s_e=\varepsilon\,\mathbf 1_{\{h=r\}} .
\]
The number of ones is even except at the root when \(\varepsilon=1\). We suppress the chosen root in the notation. \par\Needspace{6\baselineskip}
\noindent The adjacency rule for states \((h,s),(j,z)\) has three cases.
\begin{enumerate}
\item If \(h=j\), the states are adjacent exactly when \(s=z\).
\item If \(hj\in E(H)\), they are adjacent exactly when \(s_{hj}=z_{hj}\).
\item If \(h\ne j\) and \(hj\notin E(H)\), they are always adjacent.
\end{enumerate}
In particular, each state has a loop. Rule (3) allows a labelling to
send an edge to a pair of distinct non-neighbours without imposing
a constraint on the states. This freedom will let us ignore extra
edges in a minor model. Rule (1) makes the state constant on any
connected set carrying one label. This is what encodes contractions.

Write \(R_\varepsilon(H)\) for Roberson's graph
\citep[Definition 7.1]{R}, with all states of a single label made
pairwise adjacent. The two constructions have the same states and the
same rules (2) and (3).

\Needspace{5\baselineskip}
\begin{theorem}\label{thm:pair}
Let \(H\) be a connected simple graph with at least one edge and fix any
root \(r\in V(H)\). For every simple graph \(X\),
\[
 \hc(X,U_0(H))\ge\hc(X,U_1(H)).
\]
The inequality is strict if and only if some minor of \(X\) admits an
oddomorphism to \(H\).
\end{theorem}

\begin{proof}
Fix any labelling \(f:V(X)\to V(H)\). A \emph{lift} of \(f\) assigns states
with these labels and is a homomorphism to \(U_{\varepsilon}(H)\). The labelling \(f\) need not preserve edges. Contract each connected component of each
induced subgraph \(X[f^{-1}(h)]\) separately. Discard loops, simplify
parallel edges and delete edges with distinct labels nonadjacent in \(H\).
We obtain a minor \(D_f\) with a homomorphism \(\lambda_f:D_f\to H\).
In every lift the vector is constant on each contracted set by rule (1).
Repeated edges impose identical constraints and the deleted edges impose
none. Conversely, an assignment on \(D_f\) satisfying the vertex sums
and the matching-coordinate constraints pulls back uniquely to a lift.
We count these assignments directly.

\emph{Counting the lifts.}
For each \(e=hj\in E(H)\), let \(D_{f,e}\) have vertex set
\(\lambda_f^{-1}(\{h,j\})\) and the edges mapped to \(e\). Include its
isolated vertices. Rule (2) identifies the \(e\)-coordinates precisely
along the components \(I\) of \(D_{f,e}\). Before imposing the vertex sums,
there is one free bit per pair \((e,I)\). Let \(M_f\) be the binary matrix
with rows \(v\in V(D_f)\) and columns \((e,I)\), with entry
\(\mathbf 1_{\{v\in V(I)\}}\). Retain distinct columns even when their
entries agree. Write \(c_f\) for the number of columns and let \(\rho_f\)
be the indicator vector of \(\lambda_f^{-1}(r)\). Lifts are in bijection
with solutions of \(M_f\xi=\varepsilon\rho_f\), where \(\xi\) lists
the free bits. Write \(\im M_f\) for the column space of \(M_f\) and
\(\rk_{\FF}M_f\) for its dimension. For \(\varepsilon=0\) the solutions
form the kernel of \(M_f\), of dimension \(c_f-\rk_{\FF}M_f\).
For \(\varepsilon=1\) they form a translate of this kernel if
\(\rho_f\in\im M_f\), and there are no solutions otherwise. In particular,
\begin{equation}\label{eq:gap}
 \hc(X,U_0(H))-\hc(X,U_1(H))
 =\sum_{f:V(X)\to V(H)}
  2^{c_f-\rk_{\FF} M_f}\,
  \mathbf 1_{\{\rho_f\notin\im M_f\}} .
\end{equation}
Call \(f\) \emph{strict} if its summand is positive.

\emph{Extracting a minor.}
For a strict labelling, \(\rho_f\notin\im M_f\). Over \(\FF\) the
column space is the orthogonal complement of \(\ker M_f^{\mathsf T}\).
Thus there is a vector \(\eta\) with \(M_f^{\mathsf T}\eta=0\) and
\(\eta^{\mathsf T}\rho_f=1\). Its support \(S\subseteq V(D_f)\) satisfies
\[
 |S\cap\lambda_f^{-1}(r)|\equiv1,\qquad
 |S\cap V(I)|\equiv0\quad\text{for every column }(e,I)
 \pmod 2 .
\]
In each \(I\), pair the vertices of \(S\cap V(I)\)
arbitrarily and join each pair by its path in a spanning tree of \(I\).
Keep the edges used an odd number of times, forming the symmetric
difference of the path edge sets. The odd-degree vertices of this subgraph are exactly \(S\cap V(I)\), since internal visits contribute
twice. The edge sets for different columns are disjoint, so their union
defines a spanning subgraph \(J\) of \(D_f\) with
\begin{equation}\label{eq:marks}
 |N_J(v)\cap\lambda_f^{-1}(j)|\equiv\mathbf 1_{\{v\in S\}}\pmod 2
 \qquad(j\in N_H(\lambda_f(v))).
\end{equation}
For each \(hj\in E(H)\) count the edges of \(J\) between the two fibres
from both ends. Equation~\eqref{eq:marks} gives the same parity for the
numbers of marked vertices in the two fibres. Connectedness propagates
the odd parity of the root fibre to every fibre. Thus
\(\lambda_f:J\to H\) is an oddomorphism and \(J\mi X\).

\emph{Lifting a minor model back to the input.}
Conversely, let \(J\mi X\) and let \(g:J\to H\) be an oddomorphism.
For each \(v\in V(J)\) label its branch set by \(g(v)\), extending
arbitrarily to unused vertices of \(X\). A lift for \(\varepsilon=1\) would give
one vector \(s_v\) on each branch set. Along every model edge \(vw\)
these vectors satisfy \(s_{v,e}+s_{w,e}=0\) for \(e=g(v)g(w)\).
Add all the edge equations on \(J\) to the vertex equations at
the \(g\)-odd vertices of \(J\). For \(g(v)=h\) and \(e=hj\), the
coefficient of \(s_{v,e}\) in the sum is
\[
 |N_J(v)\cap g^{-1}(j)|+\mathbf 1_{\{v\text{ is }g\text{-odd}\}}
 \equiv0\pmod 2.
\]
On the right we obtain one, since the fibre of the root has an odd
number of odd vertices. The resulting identity \(0=1\) rules out a lift.

These equations use variables indexed by the vertices of the abstract
graph \(J\). An extra monochromatic path in \(X\) may force vectors on two
branch sets to be equal. Such an assignment would still solve all the
equations on \(J\), whose sum is contradictory even before imposing
these extra equalities. For \(\varepsilon=0\) the zero vectors always
give a lift, including at unused vertices. Hence the labelling
is strict, which proves the result by~\eqref{eq:gap}.
\end{proof}

For later use, the proof yields a criterion for each individual \(f\).
The labelling is strict exactly when some spanning subgraph of \(D_f\) admits
\(\lambda_f\) as an oddomorphism. The reverse direction follows by
restricting any proposed lift to that subgraph and summing its equations.

\para{Comparison with Roberson.}
The parity system after contraction is the fixed-map calculation of
\citet[Theorem 3.6 and proof of Theorem 3.13]{R}, with equal coordinates
identified before the matrix is formed. For \(R_\varepsilon(H)\) one
deletes the edges with equal labels instead of contracting them.
As before, one also deletes edges sent to nonadjacent distinct labels.
For each \(f\) the same proof now characterises strictness by an
oddomorphism on a spanning subgraph of the graph left after deletion,
with the prescribed labels \(f\). Allowing all labellings gives the
subgraph criterion proved by \citet[Theorem 7.3 and Lemma 7.4]{R}. The change
in Theorem~\ref{thm:pair} is the equality rule within each label and
the resulting equivalence with a minor witness in both directions.

\para{Disconnected bases.}
The analogue of Theorem~\ref{thm:pair} fails if we apply the same
definition to a disconnected \(H\) with a single root.
For \(H=K_2\sqcup K_2\), the disjoint union of two edges, each label
has a unique state. Changing the bit at the root removes one edge
between two states. The counts from \(X=K_2\) consequently differ by two,
although an oddomorphism to \(H\) needs at least four vertices.

\para{The six states over a triangle.}
Take \(H=K_3\) on \(1,2,3\) with root \(1\). Order the coordinates at
these vertices as \((12,13),(12,23),(13,23)\), respectively. For
\(i\in\{0,1\}\) the states are
\[
  1_i=(1,(i,i+\varepsilon)),\quad
  2_i=(2,(i,i)),\quad 3_i=(3,(i,i)).
\]
Besides the six loops, the edges are \(1_i2_i,\ 2_i3_i,\ 3_i1_{i+\varepsilon}\),
where the subscript is read modulo two. Thus \(U_0(K_3)\) consists
of two triangles with loops at all vertices, and \(U_1(K_3)\) is a
six-cycle with a loop at each vertex.

A homomorphism from \(C_4\) is a closed walk of length four with a
specified start. In the first target there are \(2\cdot3^4=162\)
such walks. In the second, a step has displacement \(0,+1\) or \(-1\).
Closure forces total displacement zero, since four steps cannot go
around the cycle. According as zero, two or four steps move, there
are \(1,12,6\) choices per start, giving \(6(1+12+6)=114\).

\begin{figure}[htbp]
\centering
\begin{tikzpicture}[x=1cm,y=1cm,font=\small,line width=.75pt,line join=round,
 lab/.style={circle,draw,fill=white,inner sep=0pt,minimum size=5.6mm,font=\small}]
 \draw (0,1)--(0,-1)--(2,-1)--(2,1);
 \draw[line width=2.15pt] (0,1)--(2,1);
 \node[lab] at (0,1) {1}; \node[lab] at (2,1) {1};
 \node[lab] at (2,-1) {2}; \node[lab] at (0,-1) {3};
 \node at (1,-1.73) {\(X=C_4\)};
 \draw[-{Stealth[length=2.3mm]}] (2.65,0)--(4.38,0)
       node[midway,above=3pt]{contract};
 \draw (4.95,-1)--(6.07,1)--(7.19,-1)--cycle;
 \node[lab] at (6.07,1) {1}; \node[lab] at (7.19,-1) {2};
 \node[lab] at (4.95,-1) {3};
 \node at (6.07,-1.73) {\(D_f=K_3\)};
 \draw[-{Stealth[length=2.3mm]}] (7.35,0)--(8.65,0);
 \node[font=\normalsize] at (11.5,0) {%
  \(\begin{pmatrix}1&0&1\\1&1&0\\0&1&1\end{pmatrix}
  \begin{pmatrix}\xi_{12}\\\xi_{23}\\\xi_{31}\end{pmatrix}
  =\begin{pmatrix}\varepsilon\\0\\0\end{pmatrix}\)};
 \node at (11.5,-1.73) {\(M_f\xi=\varepsilon\rho_f\)};
\end{tikzpicture}
\begingroup\doublespacing
\caption{Theorem~\ref{thm:pair} on \(C_4\). The vertices labelled \(1\)
share a state. The rows are in label order.}\label{fig:lift}
\endgroup
\end{figure}
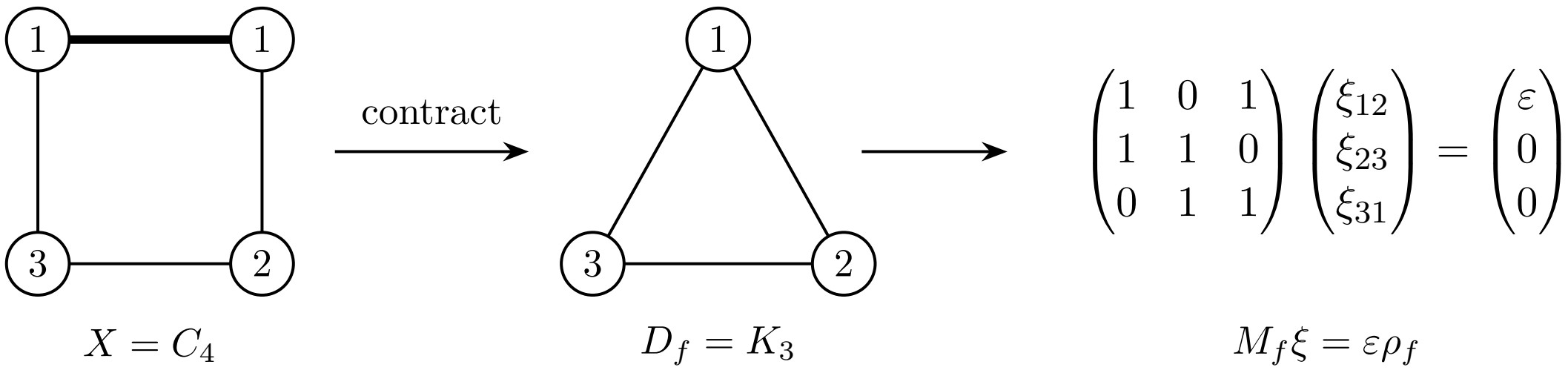

\para{Contracting an edge of a four-cycle.}
We can also see the difference \(162-114\) in the parity system.
Keep the same triangle and put \(X=C_4\).
Figure~\ref{fig:lift} shows a labelling with just one edge whose endpoints have the same label.
Its contraction gives a triangle. Each base edge contributes one
column to \(M_f\), in the order \(12,23,31\). Adding the rows of the
displayed system gives \(0=\varepsilon\) over \(\FF\). For
\(\varepsilon=0\) the three bits must agree, giving two lifts.

No subgraph of \(C_4\) admits an oddomorphism to \(K_3\). The two
neighbour-fibre counts at each vertex would have the same parity.
All degrees would therefore be even, and any nonempty edge set would
have to be the full cycle.
Yet each of the three base edges must have an odd number of preimages,
forcing an odd total. Hence no labelling is strict for the complete
fibres. For \(U_\varepsilon\) a strict labelling must contract an edge,
since without a contraction its witness would be a subgraph of \(C_4\).
Surjectivity leaves room for only one contraction. There are four choices for the edge and \(3!\) assignments of
labels to the resulting triangle. Each has two lifts at \(\varepsilon=0\)
and none at \(\varepsilon=1\), giving the entire gap \(24\cdot2=48\).

\subsection*{Simple targets and the colour bound}

For a positive integer \(q\), let \(T_{\varepsilon}(H,q)=U_{\varepsilon}(H)\times K_q\), where
adjacency in the product requires adjacency in both coordinates.
These targets are simple because \(K_q\) has no loops. Write
\(\colourings_q(X)=\hc(X,K_q)\). The two coordinates of a homomorphism
into the product can be chosen independently, so
\begin{equation}\label{eq:product}
 \hc(X,T_{\varepsilon}(H,q))=\colourings_q(X)\hc(X,U_{\varepsilon}(H)).
\end{equation}

\Needspace{5\baselineskip}
\begin{corollary}\label{cor:test}
For \(H=\K\), \(t\ge1\) and \(q\ge1\), the count into \(T_0(H,q)\) exceeds that into
\(T_1(H,q)\) if and only if \(H\mi X\) and \(\chi(X)\le q\).
For \(t\ge3\), \eqref{eq:recognition} holds with
\(A_t=T_0(H,t+1)\) and \(B_t=T_1(H,t+1)\), each of order
\((t+1)(2^t+2t)\).
\end{corollary}
\begin{proof}
By Theorem~\ref{thm:root} and transitivity, any minor of \(X\) admitting
an oddomorphism to \(H\) forces \(H\mi X\). The identity on \(H\)
proves the converse. The first claim follows from
Theorem~\ref{thm:pair} and~\eqref{eq:product}.

Now take \(t\ge3\). By \citet[Theorem 1.1]{CRS}, every nonempty \(n\)-vertex graph in \(\F\)
has at most \((t+1)(n-1)/2\) edges. Every nonempty subgraph satisfies
the same bound with its own order, so it has a vertex of degree at most
\(t\). Greedy colouring in reverse deletion order gives \(\chi(X)\le t+1\)
on \(\F\). Constant maps into looped states make both auxiliary counts
positive. When \(\colourings_{t+1}(X)=0\), both product counts vanish and
\(X\notin\F\). Finally, each pole contributes \(2^{t-1}\) states and
each common neighbour contributes two, before taking the product.
\end{proof}

The colour bound is tight for this product construction since
\(K_{t+1}\in\F\). Without the positivity condition, \(K_{t+2}\)
would be accepted. The lower bound in Proposition~\ref{prop:size}
concerns all simple pairs subject to this decision rule.

\para{The gap on the base graph.}
Write \(\Aut(H)\) for the group of adjacency-preserving permutations
of \(V(H)\). For \(X=H\), a strict labelling in~\eqref{eq:gap} must be onto and hence
bijective. Each edge of \(H\) must occur between its two fibres by
oddness. Since source and target have the same number of edges, the
labelling is an automorphism. Every automorphism works. At \(\varepsilon=0\) its
lifts correspond to edge sets with even degree everywhere.
Choose the bits outside a spanning tree freely. Working from the
leaves towards the root fixes the tree bits uniquely, with even degree
at the root automatic by the degree sum. This gives
\(2^{|E(H)|-|V(H)|+1}\) choices. The same factor occurs in the count of label-preserving maps to
Cai--Fürer--Immerman graphs in \citet[Lemma 3.1]{D}. Summing over the automorphisms gives
\begin{equation}\label{eq:base}
 \hc(H,U_0(H))-\hc(H,U_1(H))
 =|\Aut(H)|\,2^{|E(H)|-|V(H)|+1}.
\end{equation}
For \(H=\K\), \(t\ge3\), we can swap the poles and permute their
common neighbours independently. Thus \(|\Aut(H)|=2\cdot t!\) and
the gap is \(2^t t!\).

\section{A fixed pair for a minor-closed class}\label{sec:classes}

Let \(\C\) be a minor-closed class containing \(K_1\) and closed under
disjoint unions. Assume that it is \emph{proper}, so it omits some graph.
The set \(\HH\) of minimal obstructions,
up to isomorphism, is nonempty and finite by the graph minor theorem
\citep{RS}. Every graph outside \(\C\) contains one of them as a minor.
Each obstruction is connected, since otherwise its
components would belong to \(\C\) by minimality, as would their disjoint
union. Since \(K_1\in\C\), closure under disjoint unions and vertex
deletions puts every edgeless graph in \(\C\), so every obstruction
has at least one edge.

\para{Choosing the palette.}
Let \(h=\min_{H\in\HH}|V(H)|\). Every graph of order below \(h\)
belongs to \(\C\), so \(K_{h-1}\in\C\),
whereas \(K_h\) contains a smallest obstruction and is excluded.
Choose any integer \(q\) bounding \(\chi\) on \(\C\). The elementary
bound \(q=2^{h-2}\) follows from the layering argument of \citet{W64}.
For \(h=2\) one colour suffices. For \(h\ge3\) take distance layers
from a root in each component. The union of all earlier layers is
connected and touches every vertex in a given positive layer.
A \(K_{h-1}\)-model in that layer would therefore extend to a
\(K_h\)-model. The root layer is a singleton, so induction colours each
layer with \(2^{h-3}\) colours. Using disjoint palettes on even and odd
layers suffices, since edges span at most one layer.

A much smaller palette follows from the density bounds of
\citet{Kos} and \citet{Tho}. Every nonempty subgraph has a vertex
of degree \(O(h\sqrt{\log h})\), so greedy colouring gives a palette
of that order. In their preprint, \citet{Nor} announce a linear bound.
In a subsequent preprint, \citet{PW} give the explicit choice \(q=200(h-1)\).
These bounds reduce the target orders. Wagner's bound already supplies
the palette needed for Theorem~\ref{thm:class}.

Choose a root in each \(H\in\HH\). Denote disjoint union by
\(\bigsqcup\) and form the two simple graphs
\begin{equation}\label{eq:canonical}
 Z_{\varepsilon}(\HH,q)=\bigsqcup_{H\in\HH} T_{\varepsilon}(H,q)\qquad (\varepsilon=0,1).
\end{equation}

\Needspace{5\baselineskip}
\begin{theorem}\label{thm:class}
For \(\C,\HH,q\) as above and any choice of roots, the following are equivalent.
\begin{enumerate}
\item \(\C\) is closed under weak oddomorphisms.
\item For every simple graph \(X\),
\[
 X\in\C\quad\Longleftrightarrow\quad
 \hc(X,Z_0(\HH,q))=\hc(X,Z_1(\HH,q))>0 .
\]
\end{enumerate}
\end{theorem}

\begin{proof}
Write \(\cc(X)\) for the set of components of \(X\) and
abbreviate the targets to \(Z_0,Z_1\). The image of a connected component
lies in one summand of the disjoint union, even if that summand is
itself disconnected. Using~\eqref{eq:product} on each component gives
\begin{equation}\label{eq:classcounts}
 \hc(X,Z_{\varepsilon})=\colourings_q(X)\prod_{D\in\cc(X)}
 \left(\sum_{H\in\HH}\hc(D,U_{\varepsilon}(H))\right).
\end{equation}
All summands in parentheses are positive. By Theorem~\ref{thm:pair},
each summand for \(\varepsilon=0\) is at least its counterpart for \(\varepsilon=1\).
In particular, when \(\colourings_q(X)>0\), the products are equal
precisely when the counts agree for every \(D\) and every \(H\).
A strict inequality in one sum cannot be cancelled by another factor.

Suppose (1) holds. If \(X\in\C\), every minor of every component belongs
to \(\C\). An oddomorphism from such a minor to an \(H\in\HH\) would
put \(H\) in \(\C\). Theorem~\ref{thm:pair} now gives equality throughout,
and \(\colourings_q(X)>0\). If \(X\notin\C\), some \(H\in\HH\) occurs as a minor
of a component \(D\), since \(H\) is connected. The identity on \(H\)
gives a strict comparison for this \(D,H\). Hence the counts differ if \(X\) is \(q\)-colourable.
Otherwise both counts are zero and the rule again rejects \(X\). The empty graph gives two ones by the
empty product convention. This proves (2).

Conversely, suppose that \(F\in\C\) has a weak oddomorphism to
\(G\notin\C\). Choose \(H\in\HH\) with \(H\mi G\). Lemma~\ref{lem:transfer}
gives a minor of \(F\) admitting an oddomorphism to \(H\).
Theorem~\ref{thm:pair} yields
\(\hc(F,U_0(H))>\hc(F,U_1(H))\).
Both counts factor over components. All factors are positive
and none decreases when \(\varepsilon\) changes from one to zero. Hence some
component gives a strict comparison. Since \(\colourings_q(F)>0\), this contradicts
(2) by~\eqref{eq:classcounts}.
\end{proof}

The equivalence concerns the specific pair~\eqref{eq:canonical}. It does
not require closure under weak oddomorphisms for each individual
\(\Ex(H)\). The order of each target is
\[
 q\sum_{H\in\HH}\ \sum_{v\in V(H)}2^{\deg_H(v)-1}.
\]
The palette contributes the factor \(q\). The second factor counts
all local parity vectors. At a vertex of degree \(d\), two distinct
admissible vectors differ in some coordinate. A state at the other end
of that edge can test this coordinate. Indeed, in the even target the
zero vector is available there and distinguishes bits zero and one.
In \(U_0(H)\), merging same-label states with identical neighbourhoods
therefore leaves all \(2^{d-1}\) states at this label distinct.
Proposition~\ref{prop:size} gives a lower bound for every simple pair
implementing~\eqref{eq:recognition} for \(\F\) when \(t\ge3\).

\para{A direct consequence for h.d.-closedness.}
If condition (1) holds, then \(\C\) is h.d.-closed. To see this, fix
\(X\notin\C\) and use the pair~\eqref{eq:canonical} with \(q=\chi(X)\).
Every \(F\in\C\) still gives equal answers by~\eqref{eq:classcounts}.
When \(F\) is not \(q\)-colourable both are zero, which is harmless for
distinguishing closure. For \(X\), some component contains an obstruction
as a minor, so at least one comparison is strict and the colour factor
is positive. Thus \(X\notin\Cl(\C)\).
This gives a size bound linear in \(\chi(X)\) for fixed \(\C\).

\para{Examples.}
For planar graphs the obstructions are \(K_5,K_{3,3}\) \citep{W}.
Planarity is preserved by weak oddomorphisms
\citep[Lemma 8.2]{R}. With \(q=4\) by the four-colour theorem
\citep{Four}, each target has \(4(5\cdot2^3+6\cdot2^2)=256\) vertices.

For each fixed \(k\ge1\), closure of graphs of treewidth at most \(k\)
is due to \citet[Corollary 13]{Neu}. The planar and treewidth results
are collected in \citet[Lemma 2.7(a),(b)]{NS}. Here \(q=k+1\)
suffices. In a tree decomposition of width at most \(k\), repeatedly
discard a leaf bag contained in its neighbour. A vertex unique to a
remaining leaf bag has all its neighbours there and hence degree at most
\(k\). The single-bag case is immediate. Restricting the bags gives a decomposition after any vertex
deletions, so greedy colouring proves the bound. For \(k=0\)
the class consists of edgeless graphs and the assertion follows directly.
For each \(k\) the target construction presupposes the obstruction list.

The classes \(\Ex(K_4)\cap\F\), including the outerplanar graphs
at \(t=3\), satisfy condition (1) by \citet[Theorem 5.24]{NS}.
Theorem~\ref{thm:closed} gives the full class \(\F\).
More generally, under our standing hypotheses, closure under split-off
minors suffices. Restrict a weak oddomorphism to a witnessing subgraph
and apply \citet[Theorem 6]{K1}. For example, splitting off in a forest
keeps it acyclic, so forests satisfy the condition in this way.
For \(t\ge3\), Section~\ref{sec:root} gives a member of \(\F\) in
which splitting off creates a \(\K\)-minor.

\Needspace{12\baselineskip}
\subsection*{A limitation applying to every pair}

Without weak oddomorphism closure, the pair~\eqref{eq:canonical} fails. For some
classes one can rule out every choice of simple targets by combining
homomorphism distinguishing closure with a separate positivity argument.

\begin{proposition}\label{prop:negative}
Suppose \(Y\in\Cl(\C)\setminus\C\) and \(Y\) admits a homomorphism
to some \(F\in\C\). No simple graphs \(A,B\) satisfy
\[
 X\in\C\quad\Longleftrightarrow\quad
 \hc(X,A)=\hc(X,B)>0
\]
for all \(X\).
\end{proposition}
\begin{proof}
If the test worked, \(A\equiv_{\C}B\) would force equality also on \(Y\).
Positivity on \(F\) gives \(F\to A\). Composition with \(Y\to F\)
gives \(Y\to A\), forcing acceptance of \(Y\).
\end{proof}

\para{An application of a recent preprint.}
The general obstruction above is independent of the following
example, which uses \citet[Theorem 14]{K2}. Take the circulant \(Y\) on the integers modulo \(91\), in
which two vertices are adjacent if their difference is \(\pm1\) or \(\pm5\), and set \(\C=\Ex(Y)\).
The parameters \(r=5\) and \(q=91\) in the notation of that theorem
satisfy the
unit condition (use \(2\) modulo \(5\)), \(91\equiv1\bmod 5\)
and \(91>4\cdot5^2-2\cdot5=90\). It follows that
\(Y\in\Cl(\Ex(Y))\). Connectedness of \(Y\) gives closure under disjoint unions. We have
\(K_5\in\C\) by order and \(Y\to K_5\) by greedy colouring since
\(\deg_Y(v)=4\) for all \(v\). Thus Proposition~\ref{prop:negative}
rules out every pair using the equality-and-positivity test for this
class. The argument leaves open other functions of the two answers.

\section{The effect of contractions on parallel paths}\label{sec:theta}

Let \(\Theta_{t,L}\) consist of \(t\ge3\) paths of
length \(L\ge2\) with common endpoints \(p_1,p_2\) and pairwise disjoint interiors. For \(L=2\) this is
\(\K\). Every \(\Theta_{t,L}\) has a \(\K\)-minor. Already at \(L=3\)
the two constructions behave differently. For the targets with complete
fibres the gap is zero, whereas for the targets of Theorem~\ref{thm:pair}
it is \(6^t t!\). For every odd \(L\ge3\), replacing \(U_\varepsilon\) with
\(R_\varepsilon\) in Corollary~\ref{cor:test} would in fact accept
\(\Theta_{t,L}\) incorrectly. As the next proposition shows, the two
looped counts are equal. They are positive by constant maps, and their
colour factor is positive because the graph is bipartite. Thus the
distinction survives passage to simple targets.

For either family \(\mathsf{G}\in\{U,R\}\), define its count difference by
\[
 \Delta_{\mathsf{G}}(t,L)=
 \hc(\Theta_{t,L},\mathsf{G}_0(\K))-\hc(\Theta_{t,L},\mathsf{G}_1(\K)).
\]
These counts are taken before the colour product.

\begin{proposition}\label{prop:theta}
For all integers \(t\ge3\) and \(L\ge2\),
\begin{align}
 \Delta_U(t,L)
 &= 2^t t!\left(\sum_{k=1}^{\lfloor L/2\rfloor}
       \binom{L}{2k}\,2^{(t-1)(k-1)}\right)^t, \label{eq:theta}\\
 \Delta_R(t,L)
 &=\begin{cases}
  0 &\text{if \(L\) is odd},\\
  2^t t!\,2^{t(t-1)(L/2-1)} &\text{if \(L\) is even}.
 \end{cases}\label{eq:oldtheta}
\end{align}
\end{proposition}

\begin{proof}
First consider \(U\). For a strict labelling \(f\), let \(D_f\) be the
contracted graph in the proof of Theorem~\ref{thm:pair}. Some spanning
subgraph \(J\) of \(D_f\) admits the induced labelling \(\lambda_f\) as an oddomorphism.
An odd vertex above either pole has degree at least \(t\). A contracted
set missing \(p_1,p_2\) is an interval internal to one path and has at most
two boundary edges. Thus the sets containing \(p_1\) and \(p_2\) must be
distinct. They have the two pole labels \(a,b\), in one of two orders.

Each of these sets meets each path in a prefix from its endpoint and
has at most one boundary edge there. As it must have degree at least
\(t\) in \(J\), all \(t\) paths must contribute, with distinct first
neighbour labels \(x_1,\ldots,x_t\). No path can shrink to a single edge,
since \(a,b\) are nonadjacent. No vertex of degree one is possible in
\(J\), because \(\K\) has minimum degree two and local parities must
agree. Starting at the first retained edge and proceeding along the path,
every subsequent edge between consecutive contracted sets must therefore
also be present in \(J\).

Fix the order \(a,b\). On suppressing consecutive repetitions of a label,
each path has length \(2k\) for some \(1\le k\le\lfloor L/2\rfloor\).
Each internal vertex with a pole label has degree two and is even since
\(t\ge3\). Its two neighbours must have the same label. The reduced
sequence on the path whose first internal label is \(x_i\) therefore has the form
\[
 y_0,x_i,y_1,x_i,\ldots,y_{k-1},x_i,y_k,\qquad
 y_0=a,\quad y_k=b,\quad y_j\in\{a,b\}.
\]
Conversely, all such choices work when the first internal labels form a permutation.
Indeed, the two endpoints are odd and the internal pole-labelled vertices
are even. An occurrence of \(x_i\) is odd exactly when the neighbouring
pole labels differ. Since \(y_0\ne y_k\), the number of changes of
pole label is odd. Thus every fibre has an odd number of odd vertices.
The fixed-labelling criterion proves strictness.

\emph{Counting a path with its endpoint coordinates fixed.}
There are \(\binom L{2k}\) choices for the edges at which the label
changes and \(2^{k-1}\) choices of the internal pole labels.
The equalities within a run of one label determine all its states
from the first, so we may count on the reduced sequence.
For a lift with \(\varepsilon=0\), the two bits at each occurrence
of \(x_i\) agree. At a pole occurrence both incident edges of this
path use the same coordinate, indexed by \(x_i\).
Writing \(s^{(j)}_i\) for this coordinate at the \(j\)-th pole
occurrence, we obtain
\[
  s^{(0)}_i=s^{(1)}_i=\cdots=s^{(k)}_i=\beta_i,\qquad
  \beta_1+\cdots+\beta_t=0\quad\text{in }\FF .
\]
The two endpoints impose the same displayed sum, giving \(2^{t-1}\)
choices for the path bits. For fixed \(\beta_i\), each internal
pole occurrence contributes
\[
 \bigl|\{s\in\FF^t:s_i=\beta_i,\ \textstyle\sum_{j\ne i}s_j=\beta_i\}\bigr|
 =2^{t-2},
\]
since all but one of the \(t-1\) remaining coordinates are free.
Every occurrence of \(x_i\) is now determined. Thus the factor for
one path, after fixing the path bits, is
\[
 \sum_{k=1}^{\lfloor L/2\rfloor}
 \binom L{2k}\underbrace{2^{k-1}}_{\text{pole labels}}\,
 \underbrace{(2^{t-2})^{k-1}}_{\text{pole states}}.
\]
With those bits fixed, choices on the \(t\) paths are independent. Taking the
\(t\)-th power and multiplying by \(2\cdot t!\) for the pole order and
permutation and \(2^{t-1}\) for the bits proves~\eqref{eq:theta}.

For \(R\), the strictness criterion uses a subgraph without contractions.
The same degree argument forces every edge of every path to be used.
Equal consecutive labels would delete an edge, so strictness requires
\(2k=L\) on every path. For even \(L\) the preceding count then has
just the term \(k=L/2\), with no choice of positions. For odd \(L\)
there is no such term. This gives~\eqref{eq:oldtheta}.
\end{proof}

\Needspace{6\baselineskip}
For \(L=3\) with endpoints labelled \(a,b\), the three possible strict
sequences on a path using the label \(x_i\) are
\[
 (a,a,x_i,b),\qquad(a,x_i,x_i,b),\qquad(a,x_i,b,b).
\]
The repeated pair specifies which edge to contract. Together the paths account
for the factor \(3^t\) relative to the base gap~\eqref{eq:base}.
In particular, \(\Delta_U(3,3)=1296\).

\section{Limits of fixed queries}\label{sec:left}

\subsection{Reversing the queries}
\citet{C} prove, in particular, that planarity cannot be decided by
finitely many fixed left counts. This is also Theorem~5.2 of their
conference paper \citep{Cconf}. The same
general obstruction applies to any proper minor-closed class \(\C\)
closed under disjoint unions and containing all forests. Here is a short
argument. Let \(m\ge1\) bound the query orders. Replace each edge of an excluded graph by a sufficiently long path with fresh internal vertices to obtain a graph \(X\notin\C\)
of order greater than \(m\) with no cycle of length at most \(m\).
Write \(\binom{V(X)}m\) for the family of \(m\)-element subsets of
\(V(X)\). Every homomorphism from a test graph \(F\) on at most \(m\)
vertices has image in some such set. By inclusion-exclusion,
\[
 \hc(F,X)=\sum_{\varnothing\ne \mathcal S\subseteq\binom{V(X)}m}
 (-1)^{|\mathcal S|+1}\hc\bigl(F,X[\bigcap_{S\in\mathcal S}S]\bigr).
\]
Each induced graph in the sum has at most \(m\) vertices and is
therefore a forest. For nonempty \(F\), an empty intersection contributes
zero. Move the terms with negative sign to the left. For connected nonempty \(F\), addition of counts corresponds to
disjoint union of targets. The two resulting targets are independent of
\(F\), one containing \(X\) and the other a forest. Equality extends to
all \(F\) of order at most \(m\) by multiplication over components.

For \(\F\), we can require both inputs to be connected and bipartite,
give them the same order, and determine the order of a smallest
distinguishing test for this particular pair.

\Needspace{6\baselineskip}
\begin{proposition}\label{prop:left}
Let \(t\ge3\) and let \(L\ge4\) be even. There exist connected bipartite
graphs \(P,Q\) on \(2+t(L-1)\) vertices with \(P\notin\F\) and \(Q\in\F\)
such that
\begin{align*}
 \hc(F,P)&=\hc(F,Q) &&\text{for every \(F\) with \(|V(F)|<L\)},\\
 \hc(C_L,Q)-\hc(C_L,P)&=4L .
\end{align*}
\end{proposition}

\begin{proof}
Take \(P=\Theta_{t,L}\), calling the two common endpoints the poles. To obtain \(Q\), keep \(t-2\) of the paths
and attach one fresh \(L\)-cycle at each endpoint. The two cycles
meet the retained paths only at their respective endpoints. Both graphs
have the stated order and are bipartite because \(L\) is even.
See Figure~\ref{fig:theta}.

\begin{figure}[htbp]
\centering
\begin{tikzpicture}[x=1.08cm,y=.91cm,line width=.72pt,line join=round,
 every node/.style={font=\small},pt/.style={circle,fill=black,inner sep=1.45pt},
 pole/.style={circle,fill=black,inner sep=2.3pt}]
 \foreach \y in {-1.32,-.44,.44,1.32}{
  \draw (0,0) -- (1,\y) node[pt] {} -- (2,\y) node[pt] {} -- (3,\y) node[pt] {} -- (4,0);
 }
 \node[pole] at (0,0) {}; \node[pole] at (4,0) {};
 \node at (2,-1.88) {\(P\)};
 \begin{scope}[shift={(7.2,0)}]
 \foreach \y in {-.54,.54}{
  \draw (0,0) -- (.72,\y) node[pt] {} -- (1.44,\y) node[pt] {} -- (2.16,\y) node[pt] {} -- (2.88,0);
 }
 \draw (0,0) -- (-.74,.92) node[pt] {} -- (-1.48,0) node[pt] {} -- (-.74,-.92) node[pt] {} -- cycle;
 \draw (2.88,0) -- (3.62,.92) node[pt] {} -- (4.36,0) node[pt] {} -- (3.62,-.92) node[pt] {} -- cycle;
 \node[pole] at (0,0) {}; \node[pole] at (2.88,0) {};
 \node at (1.44,-1.88) {\(Q\)};
 \end{scope}
\end{tikzpicture}
\begingroup\doublespacing
\caption{For \(t=L=4\), the large dots mark the poles of \(P\) and \(Q\).
The rooted neighbourhoods agree in pairs at radius one.}\label{fig:theta}
\endgroup
\end{figure}
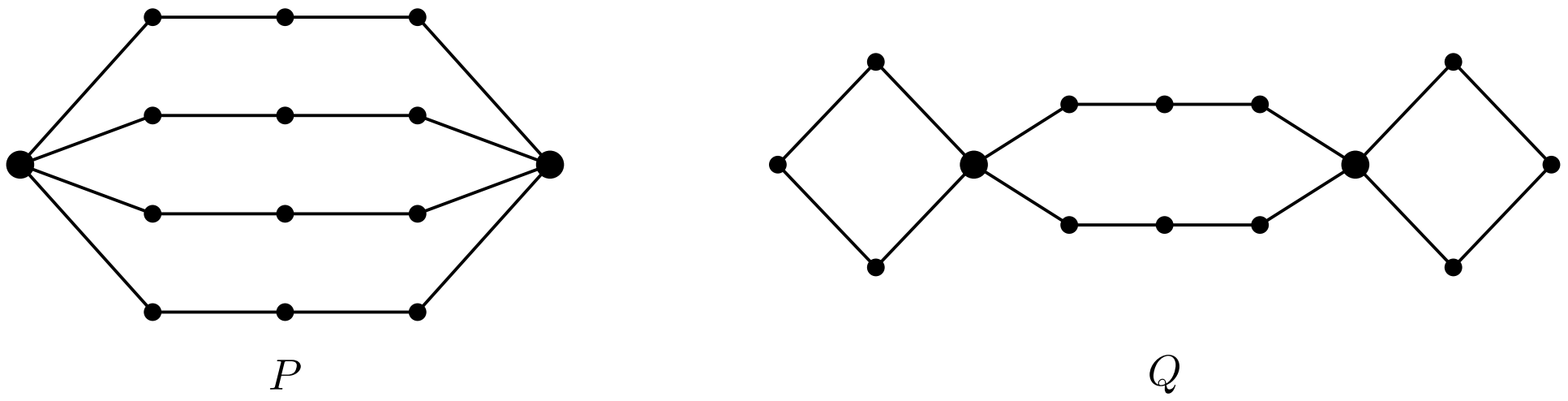

Shortening the paths in \(P\) gives a \(\K\)-minor. In \(Q\) any
2-connected minor lies in one summand of the one-vertex sums, by the
argument in Section~\ref{sec:root}. The \emph{cycle rank} of a graph with \(m\)
edges, \(n\) vertices and \(c\) components is \(m-n+c\). It cannot
increase under deletions and contractions. Each attached cycle has
rank one and the central graph has rank \(t-3\). Both ranks are smaller
than \(t-1\), the rank of \(\K\). Thus \(Q\in\F\).

Set \(d=L/2-1\). Write \(B_d^X(x)\) for the rooted ball in \(X\), the induced graph on
the vertices at distance at most \(d\) from \(x\), with \(x\)
distinguished.
Every such ball in either graph is a tree. An edge outside a breadth-first
tree would yield a cycle of length at most \(2d+1<L\). A ball contains
at most one pole, since the poles are distance \(L\) apart.
For each pole there is one root at distance zero and exactly \(t\)
roots at each distance \(1,\ldots,d\). In \(Q\) two of the directions
run around the attached cycle. If the root is on that cycle at
distance \(k\le d\) from its pole, the explored arcs extend
\(k+d\) steps in one direction from the pole and \(d-k\) in the
other. Since \(k+d<L-(d-k)\), the arcs do not meet again, and
\(2d+1<L\) excludes an edge joining their tips. For a root on a
retained path the two cycle arcs are even shorter when \(k>0\).
Thus the unique pole within the ball and its distance from the root
determine the rooted tree, since every non-pole has degree two in
the full graph. All other
balls are paths rooted at their midpoint. This proves that the two
multisets of rooted balls agree.

For a connected nonempty \(F\) of order \(s<L\), take a centre \(c\) of any
spanning tree, that is, a vertex minimising the largest distance to
another vertex in the tree. This largest distance is at most
\(\lceil(s-1)/2\rceil\le d\), since a midpoint of a longest path
in a tree is a centre and the path has at most \(s-1\) edges. Every homomorphism sends the whole graph
into the ball around the image of this centre. Writing a subscript
\(c\mapsto x\) to restrict the image of \(c\), we have
\[
 \hc(F,X)=\sum_{x\in V(X)}
 \hc_{c\mapsto x}\bigl(F,B_d^X(x)\bigr).
\]
Each summand depends only on the rooted ball, so the two multisets
give equal sums. For disconnected \(F\), multiply over components,
including the empty product.

Non-injective maps from \(C_L\) contribute equally by inclusion-exclusion
over identifications of vertex pairs. Every nontrivial identification gives
a graph on fewer than \(L\) vertices after simplifying parallel edges.
A loop makes both counts zero. The only \(L\)-cycles of \(Q\) are its
two attached cycles, and \(P\) has none. Two orientations and \(L\) starting vertices per cycle give \(4L\) injective maps.
\end{proof}

Choosing \(L\) larger than every proposed test order rules out any finite
list of fixed left queries even if the input order is supplied separately.
Also, \(P\) and \(Q\) each admit a homomorphism to and from \(K_2\).
By composition they answer every homomorphism existence query identically
in either direction. We make no lower-bound claim for adaptive exact
left queries.

\subsection{How small can two right targets be?}\label{sec:limits}

The parity construction spends exponentially many states on the
two poles. To obtain a bound independent of that construction, we
probe the number of common neighbours of an edge in each target.

For \(j\ge0\), let \(J_j\) consist of an edge \(uv\) and \(j\) more
vertices each adjacent just to \(u\) and \(v\). In a simple target \(G\)
let \(c_G(x,y)=|N_G(x)\cap N_G(y)|\). An \emph{oriented edge} means
an ordered pair \(x,y\) of adjacent vertices. Once the image of \(uv\)
is fixed, the other vertices can choose their images independently.
Hence
\[
 \hc(J_j,G)=\sum_{(x,y):\,xy\in E(G)} c_G(x,y)^j ,
\]
with \(0^0=1\). Attaching leaves to \(u,v\) will let us separate
these moments according to the two endpoint degrees.

\Needspace{6\baselineskip}
\begin{proposition}\label{prop:size}
Suppose two simple targets \(A,B\) recognise \(\F\), \(t\ge3\), by
equality and positivity as in~\eqref{eq:recognition}. Their orders
are equal to some \(n\) satisfying
\[
   n\ge 2t+2 \qquad\text{and}\qquad n=\Omega(t^2/\log t).
\]
\end{proposition}
\begin{proof}
Testing \(K_1\) gives equal orders. Since \(K_3\in\F\), each target
contains a triangle. Both counts on \(J_t\) are therefore positive.
They must differ, because deleting \(uv\) leaves \(\K\).
In contrast, for \(0\le j<t\), \(J_j\) has too few vertices to
contain a \(\K\)-minor. Adding any numbers \(r,s\ge0\) of new leaves
at \(u,v\), respectively, preserves this exclusion by the one-vertex
sum argument in Section~\ref{sec:root}.

For \(1\le a,b<n\) and \(G=A,B\), let \(m_G(a,b,k)\) count the
oriented edges whose endpoint degrees in order are \(a,b\) and
whose ends have \(k\) common neighbours. Set
\(\delta_{abk}=m_A(a,b,k)-m_B(a,b,k)\). The counts on the graphs
with leaves give
\[
  \sum_{a,b} a^r b^s\sum_k\delta_{abk}k^j=0
      \qquad(0\le j<t,\ r,s\ge0).
\]
Fix \(a_0,b_0\in\{1,\ldots,n-1\}\). By linearity we may replace
\(a^rb^s\) by any polynomial in \(a,b\). In particular we may use
\[
 \prod_{\substack{1\le i<n\\i\ne a_0}}\frac{a-i}{a_0-i}
 \prod_{\substack{1\le i<n\\i\ne b_0}}\frac{b-i}{b_0-i}.
\]
Only the pair \(a_0,b_0\) survives. Thus
\(\sum_k\delta_{abk}k^j=0\) for each \(j<t\) and each degree pair. For \(j=t\) the sum
is nonzero for at least one pair by the test on \(J_t\).

Reversing an oriented edge interchanges its endpoint degrees and
preserves its common-neighbour count. Hence \(\delta_{abk}=\delta_{bak}\),
so we may choose such a pair with \(a\le b\).
The nonzero polynomial \(P(z)=\sum_k\delta_{abk}z^k\) has a zero of
order \(t\) at \(1\). Indeed, \(P^{(j)}(1)\) replaces \(k^j\) in
the moments by the falling factorial, a monic polynomial of degree \(j\).
For adjacent vertices the common neighbourhood has size at most \(a-1\)
and at least \(a+b-n\), by taking the union of their neighbourhoods.
Divide \(P\) by the largest power of \(z\) that divides it.
The resulting polynomial \(Q\) has the same multiplicity at \(1\)
and a nonzero integer constant term. Its degree \(D\) is bounded by the
width of the interval of possible common-neighbour counts, so
\[
 D\le a-1-\max\{0,a+b-n\}=\min\{a-1,n-b-1\}.
\]
Since \(a+(n-b)\le n\), the smaller of \(a\) and \(n-b\) is at most
\(n/2\). Hence \(D\le n/2-1\). A zero of order \(t\) requires \(D\ge t\),
giving \(n\ge2t+2\).

For the second, write \(Q(z)=\sum_{i=0}^D q_i z^i\).
The sum of the absolute values of its coefficients is at most \(2n(n-1)\),
the total number of possible oriented edges in the two targets.
Put \(\lambda=1/(2n^2)\). Then
\[
 \lambda\left(\sum_{i=1}^D |q_i|^2\right)^{1/2}
 \le \lambda\sum_{i=1}^D |q_i|
 \le (n-1)/n .
\]
As \(|q_0|\ge1\), the coefficient condition of \citet[Theorem 2.2, p.~388]{BEK}
holds. For \(0<\lambda\le2^{-1/2}\), the second estimate in that theorem
bounds the multiplicity at \(1\) by
\(\min\{D,C\sqrt{D\log(1/\lambda)}\}\), with an absolute constant \(C\).
Our choice of \(\lambda\) lies in this range. Squaring the bound gives
\[
 t^2\le C^2 D\log(2n^2).
\]
Since \(D\le n/2-1\), we have \(t^2=O(n\log n)\).
If \(n<t^2\), use \(\log n<2\log t\) to obtain \(n=\Omega(t^2/\log t)\).
For \(n\ge t^2\) the same lower bound follows directly.
\end{proof}

\subsection{What can one right count decide?}\label{sec:one}

A rule on a single count amounts to choosing a set \(S\) of nonnegative
integers and accepting \(X\) when \(\hc(X,G)\in S\) for one fixed
simple target \(G\). In particular, asking for membership in a
fixed set already allows every decision rule on the answer.
Any successful \(G\) must contain \(K_{t+1}\). Otherwise that clique
and a clique of order greater than both \(t+1\) and \(|V(G)|\) would
give zero despite their opposite membership in \(\F\).
The next two obstructions each leave one of the choices \(G,S\)
unrestricted.

\Needspace{11\baselineskip}
\begin{proposition}\label{prop:one}
For every \(t\ge3\), a one-count rule fails to recognise \(\F\) if
either of the following holds.
\begin{enumerate}
\item In each triangle of \(G\), the three edges have the same number
of common neighbours of their ends.
\item The set \(S\) is ultimately periodic, meaning that above some
threshold membership depends only on the residue modulo a fixed
integer \(m\ge1\).
\end{enumerate}
\end{proposition}
\begin{proof}
For (1), compare \(J_t\) with the fan obtained by adjoining a universal
vertex to a path on \(t+1\) vertices. The fan is outerplanar (draw the
path along a polygon and all the new edges from the remaining vertex),
so it belongs to \(\mathcal F_3\subseteq\F\). Both graphs start with
an edge and add \(t\) vertices, one triangle at a time. For \(J_t\)
the supporting edge is fixed. For the fan it is the edge between
the universal vertex and the current last path vertex.

Map the starting edge to an oriented edge \(xy\) of \(G\).
In the fan each successful step replaces the image of the supporting
edge by another edge of the same triangle in \(G\). By (1) the number of choices at every
step is \(c_G(x,y)\), even though the image edge may change. Hence
both graphs contribute \(c_G(x,y)^t\) for each initial choice.
They have equal counts and opposite membership in \(\F\).

For (2), a target with no edges already fails on \(K_2\) and \(\K\).
Otherwise choose \(r\ge t\) with \(r\equiv1\pmod{p-1}\) for every
prime \(p\mid m\), by taking \(r=1+\ell\prod_{p\mid m}(p-1)\) for a sufficiently
large integer \(\ell\). Put
\[
 a=\hc(K_{2,1},G),\qquad b=\hc(K_{2,r},G).
\]
Both are at least two, since each bipartition can map to an edge in
either order. For any \(j\ge1\) one has
\[
 \hc(K_{2,j},G)=\sum_{x,y\in V(G)}c_G(x,y)^j ,
\]
now including \(x=y\). Fermat's little theorem gives \(a\equiv b\bmod p\)
for each \(p\mid m\), including terms divisible by \(p\).

Take a sufficiently large multiple \(N\) of \(m!\).
Compare \(N(r+2)\) disjoint copies of \(K_{2,1}\) with \(3N\)
disjoint copies of \(K_{2,r}\). The orders agree and only the first
graph belongs to \(\F\). Their counts are \(a^{N(r+2)}\) and
\(b^{3N}\). For every prime power \(p^e\) exactly dividing \(m\),
either both bases are divisible by \(p\), giving two zeros modulo
\(p^e\) as \(N\ge e\), or both are units. In the latter case both
powers are one modulo \(p^e\) by Euler's theorem, since the group
of units has order \(p^{e-1}(p-1)\le m\), which divides \(m!\). The counts agree modulo \(m\)
and eventually both exceed the threshold. This also covers \(m=1\).
\end{proof}

Condition (1) includes all cliques, so counting proper colourings with
one fixed palette fails for every decision set. Condition (2) covers
any fixed Boolean combination of comparisons with constants and
congruence tests. Neither condition covers the fully unrestricted question.

\section{Computational checks}\label{sec:checks}

The proofs are independent of computation. We checked the examples
in Figures~\ref{fig:cut} and~\ref{fig:lift} directly from their edge
sets and labellings. The script \texttt{reproduce.sh} in the public
repository runs all the checks and compares the results with the
expected outputs.

For Theorem~\ref{thm:pair} we used all 209 isomorphism types of simple graphs
on zero to six vertices. We took all nine connected bases of orders two
to four and the four additional bases \(K_{2,3},K_{2,4},K_{3,3},K_5\).
Testing every vertex as root, including equivalent choices, gives
\(54\cdot209=11\,286\) comparisons. One procedure counted maps directly
by intersecting neighbourhoods. The other tested oddomorphisms by definition
and searched minors by vertex deletion, edge deletion and edge contraction.
The procedures agreed throughout. In particular, for \(H=K_3\) and \(X=C_4\)
the counts are \(162,114\) with the equality rule and \(276,276\)
with complete fibres.

For Theorem~\ref{thm:class} we counted directly into the two 26-vertex
targets for linear forests (disjoint unions of paths, including isolated
vertices), with obstructions \(K_3,K_{1,3}\) and \(q=2\).
The triangle contributes \(3\cdot2\) states, the centre of the claw
contributes \(4\), and its three leaves contribute one each.
The colour product therefore gives \(2(3\cdot2+4+3\cdot1)=26\)
vertices per target. There were 30 positive equalities, 32 strict inequalities and 147 pairs
of zeros. We also checked the edgeless class with \(q=1\).
For Proposition~\ref{prop:theta} we fixed the images \(u,v\) of the
endpoints. Each path can be mapped independently to any walk of length
\(L\) between these images. With \(A(G)\) the adjacency matrix of \(G\), including a one on
the diagonal for each loop, this gives
\[
 \hc(\Theta_{t,L},G)=\sum_{u,v\in V(G)}\big((A(G)^L)_{uv}\big)^t .
\]
Computing these powers confirmed both formulae for
\(3\le t\le6\) and \(2\le L\le10\). Rooted balls and closed-walk counts
in Proposition~\ref{prop:left} were checked for \(3\le t\le8\) and
even \(4\le L\le16\).

For \(t=3\), the edge lists in the repository give \(\hc(K_{2,3},A_3)=6\,553\,704\) and
\(\hc(K_{2,3},B_3)=6\,543\,912\). Their difference is \(9792\), as predicted
by~\eqref{eq:product} and~\eqref{eq:base}, since \(48\colourings_4(K_{2,3})=48\cdot204\).

\Needspace{3\baselineskip}
\para{AI assistance with code.}
We used \href{https://chatgpt.com/}{OpenAI ChatGPT} (GPT-6)
to help write and run the verification code in Python, C++ and Bash.

\Needspace{12\baselineskip}
\section{Conclusion}

Requiring a constant state on every connected set of a single label
turns a subgraph test into a minor test. For \(\K\) the parity cut
then recovers the forbidden minor itself. This yields two fixed right
counts, whereas even knowing the input order does not rescue a fixed
finite list of left counts.

Two questions remain. Can one fixed simple target recognise \(\F\)
with an arbitrary decision set, beyond the cases excluded by
Proposition~\ref{prop:one}? For the equality-and-positivity rule,
can the gap between the lower bound of order \(t^2/\log t\)
and the construction of order \((t+1)(2^t+2t)\) be narrowed?
In particular, do polynomial-size targets suffice?

\Needspace{6\baselineskip}
\para{Competing interests.}
The authors declare none.

\para{Data and code availability.}
The code, example graphs, expected outputs and instructions for
Section~\ref{sec:checks} are on GitHub. No external dataset is required.
\par\noindent
\url{https://github.com/mgalazka84/k2t-homomorphism-counts} (commit \href{https://github.com/mgalazka84/k2t-homomorphism-counts/commit/f28c29c15999a0b8df6f7401e04d62eee5ad8bfc}{\texttt{f28c29c15999}}).

\begingroup\small

\endgroup
\end{document}